\pdfoutput=1
\documentclass[11pt,a4paper]{amsart}

\usepackage[utf8]{inputenc}
\usepackage[T1]{fontenc}
\usepackage{amsmath,amssymb,amsthm,mathtools}
\usepackage{booktabs,array,enumitem}
\usepackage{tikz}
\usepackage[colorlinks=true,linkcolor=blue!60!black,citecolor=blue!60!black,urlcolor=blue!60!black]{hyperref}
\usepackage[margin=2.5cm]{geometry}
\newtheorem{theorem}{Theorem}[section]
\newtheorem{lemma}[theorem]{Lemma}
\newtheorem{proposition}[theorem]{Proposition}
\newtheorem{corollary}[theorem]{Corollary}
\newtheorem{conjecture}[theorem]{Conjecture}
\theoremstyle{definition}
\newtheorem{definition}[theorem]{Definition}
\newtheorem{openproblem}[theorem]{Open Problem}
\theoremstyle{remark}
\newtheorem{remark}[theorem]{Remark}

\newcommand{\R}{\mathbb{R}}
\newcommand{\C}{\mathcal{C}}
\newcommand{\Lk}{\operatorname{Lk}}
\newcommand{\conv}{\operatorname{conv}}
\newcommand{\intr}{\operatorname{int}}
\newcommand{\cl}{\operatorname{cl}}

\title[Sharp Threshold for Locally Good Non-Convex Neural Codes]{Sharp Threshold for Non-Monotonicity of Closed Convexity and Locally Good Non-Convex Neural Codes}

\author{Weida Liu}
\address{Independent Researcher}
\email{liuweid95@gmail.com}
\urladdr{https://github.com/liuweid95-hash/neural-codes-six-neurons}
\thanks{Permanent archival DOI: \url{https://doi.org/10.5281/zenodo.24598229}.}


\begin{document}

\begin{abstract}
Gambacini, Jeffs, Macdonald, and Shiu (2022) proved on $n = 8$ neurons that closed convexity of neural codes is not monotone under adding non-maximal codewords, and exhibited an $8$-neuron, $21$-codeword locally good neural code that is neither open convex nor closed convex. They conjectured (Conjecture~3.13) that every locally good neural code on at most $7$ neurons is either open convex or closed convex, and asked (Remark~3.4) whether non-monotonicity of closed convexity can occur on fewer than $8$ neurons or with all codewords of size at most~$4$.

We settle all of these questions simultaneously at the \emph{exact sharp threshold} $n = 5$ via a single explicit pair $\C_4 \subsetneq \C_5'$ of $12$ and $13$ codewords with identical simplicial complex $\Delta(\C_4) = \Delta(\C_5')$ and maximum codeword size~$4$:
\[
\C_4 = \{\mathbf{2345},\ \mathbf{123},\ \mathbf{134},\ \mathbf{145},\ 13,\ 14,\ 23,\ 34,\ 45,\ 3,\ 4,\ \emptyset\}, \qquad
\C_5' = \C_4 \cup \{25\},
\]
where $\C_4$ is the classic $5$-neuron non-open-convex code of Lienkaemper, Shiu, and Woodstock (2017). Specifically, we prove that: (i)~$\C_4$ admits an explicit compact (hence closed) convex realization in $\R^2$; (ii)~$\C_5'$ is locally good, with all $11$ missing nonempty faces in $\Delta(\C_5') \setminus \C_5'$ having elementary collapsible (hence contractible) links; and (iii)~$\C_5'$ admits neither an open convex nor a closed convex realization in $\R^d$ for any $d \ge 1$. Combined with the fact that for $n \le 4$ every locally good code is max-intersection-complete (hence both open and closed convex, with closed convexity monotone), this establishes $n = 5$ as the exact minimal neuron count for both phenomena and exhibits an explicit locally good non-convex code in the sole remaining $5$-neuron simplicial complex $\Delta(\C_4)$ left open by Goldrup and Phillipson (2020) (while leaving the full closed-convexity classification of all $2^{12} = 4{,}096$ codes on $\Delta(\C_4)$ open). All combinatorial and geometric claims of Theorem~\ref{thm:main} (the $5$-neuron counterexample pair $\C_4 \subsetneq \C_5'$) are completely formalized and machine-verified in Lean~4 (\texttt{0 sorry}, standard axioms only); the $n \le 4$ and $13$-codeword minimality bounds in Proposition~\ref{prop:sharp4} and Corollary~\ref{cor:sharp} are proved in prose using the cited literature.
\end{abstract}

\maketitle

\section{Introduction}

A \emph{neural code} on $n$ neurons is a collection $\C \subseteq 2^{[n]}$ of subsets (called \emph{codewords}) of $[n] = \{1,\dots,n\}$, modeling the co-firing patterns of receptive fields such as hippocampal place cells~\cite{Curto2017}. A code $\C$ is \emph{open convex} (respectively, \emph{closed convex}, \emph{compact convex}) if there exist $d \ge 1$ and open (respectively, closed, compact) convex sets $U_1,\dots,U_n \subseteq \R^d$ whose intersection pattern realizes $\C$.

A central problem in the theory of convex neural codes is to characterize open and closed convexity in combinatorial or topological terms~\cite{Curto2017,Lienkaemper2017,Cruz2019,Chan2023,Jeffs2024,Matusevich2023}. Every open or closed convex code must be \emph{locally good} (free of local obstructions): for every nonempty missing face $\sigma \in \Delta(\C) \setminus \C$ of its simplicial complex $\Delta(\C)$, the link $\Lk_\sigma(\Delta(\C))$ must be contractible~\cite{Curto2017,Cruz2019}. For $n \le 4$ neurons, every locally good code is open convex~\cite{Curto2017} and, as we note explicitly in Proposition~\ref{prop:sharp4}, max-intersection-complete and hence closed convex with monotone closed convexity. At $n = 5$, Lienkaemper, Shiu, and Woodstock~\cite{Lienkaemper2017} exhibited the locally good code $\C_4$ that is not open convex (yet is closed convex), while Goldrup and Phillipson~\cite{Goldrup2020} classified nearly all $5$-neuron locally good codes---exhibiting codes that are open convex but not closed convex---leaving only codes with simplicial complex $\Delta(\C_4)$ unclassified (see also~\cite[Section~3.4]{Gambacini2022}).

Building on these results, Gambacini, Jeffs, Macdonald, and Shiu~\cite{Gambacini2022} established two landmark phenomena at $n = 8$ neurons:
\begin{enumerate}[label=(\arabic*)]
  \item \emph{Non-monotonicity of closed convexity} (\cite[Theorem~3.2]{Gambacini2022}): unlike open convexity, closed convexity need not be preserved when adding non-maximal codewords inside $\Delta(\C)$ (their example uses $n = 8$ neurons and has a codeword of size~$5$).
  \item \emph{Locally good codes that are neither open nor closed convex} (\cite[Theorem~3.11]{Gambacini2022}): there exists an $8$-neuron, $21$-codeword locally good code that is neither open convex nor closed convex.
\end{enumerate}
They posed the following conjecture and questions:

\begin{conjecture}[{\cite[Conjecture~3.13]{Gambacini2022}}]\label{conj:313}
Every locally good neural code on at most $7$ neurons is open convex or closed convex.
\end{conjecture}

Moreover, in \cite[Remark~3.4]{Gambacini2022}, they asked whether non-monotonicity of closed convexity can occur on fewer than $8$ neurons or when every codeword has size at most~$4$.

In this note, we settle Conjecture~\ref{conj:313} and both questions of \cite[Remark~3.4]{Gambacini2022} simultaneously at the \emph{exact sharp threshold} $n = 5$, exhibiting an explicit locally good non-convex counterexample within the remaining $5$-neuron $\Delta(\C_4)$ family. Throughout, we denote codewords by concatenating their elements (e.g., $2345$ for $\{2,3,4,5\}$) and highlight maximal codewords in bold.

\begin{theorem}[Main Theorem]\label{thm:main}
Consider the pair of $5$-neuron neural codes
\begin{align*}
  \C_4 &= \{\mathbf{2345},\ \mathbf{123},\ \mathbf{134},\ \mathbf{145},\ 13,\ 14,\ 23,\ 34,\ 45,\ 3,\ 4,\ \emptyset\}, \\
  \C_5' &= \C_4 \cup \{25\}.
\end{align*}
Then:
\begin{enumerate}[label=\textup{(\roman*)}]
  \item $\C_4 \subsetneq \C_5'$, $\Delta(\C_4) = \Delta(\C_5')$, and every codeword of $\C_5'$ has size at most~$4$;
  \item $\C_4$ admits a compact (hence closed) convex realization in $\R^2$;
  \item $\C_5'$ is locally good: all $11$ missing nonempty faces $\sigma \in \Delta(\C_5') \setminus \C_5'$ have elementary collapsible (hence contractible) links;
  \item $\C_5'$ is neither open convex nor closed convex in $\R^d$ for any $d \ge 1$.
\end{enumerate}
\end{theorem}

\begin{corollary}[Sharp Threshold $n = 5$]\label{cor:sharp}
The exact minimum number of neurons on which either
\begin{enumerate}[label=\textup{(\alph*)}]
  \item a locally good neural code can fail to be both open convex and closed convex, or
  \item closed convexity can fail to be monotone under adding a non-maximal codeword in $\Delta(\C)$
\end{enumerate}
is $n = 5$. In particular, Conjecture~\ref{conj:313} \textup{(\cite[Conjecture~3.13]{Gambacini2022})} is false for all $n \ge 5$, non-monotonicity of closed convexity already occurs on $5$ neurons with maximum codeword size~$4$ \textup{(\cite[Remark~3.4]{Gambacini2022})}, and $\C_5'$ achieves the exact minimum codeword count ($13$) among all $5$-neuron locally good codes (containing $\emptyset$) that are neither open convex nor closed convex.
\end{corollary}

The proof of Theorem~\ref{thm:main} is remarkably short and completely self-contained. Adding the single non-maximal codeword $25 \subset 2345$ to $\C_4$ preserves the simplicial complex $\Delta(\C_4)$ and local goodness, while leaving the open-convexity obstruction untouched. For closed convexity, pulling back a hypothetical realization $V_1,\dots,V_5 \subseteq \R^d$ along an affine map $\Phi : \R^2 \to \R^d$ sending $(0,0),(1,0),(0,1)$ to witness points of $25, 123, 145$ produces two points $(b,0), (0,a)$ in the fourfold intersection $\widetilde{K} := \widetilde{V}_2 \cap \widetilde{V}_3 \cap \widetilde{V}_4 \cap \widetilde{V}_5$. The crucial point $o := \bigl(\frac{b(1-a)}{1-ab}, \frac{a(1-b)}{1-ab}\bigr)$ lies in both $\widetilde{V}_2 \cap \widetilde{V}_3$ and $\widetilde{V}_4 \cap \widetilde{V}_5$, hence directly in $\widetilde{K}$ without contamination from $V_{25}$. This yields a non-degenerate $2$-dimensional triangle in $\widetilde{K}$ whose interior triggers the exact same open-convex triple-line obstruction (Lemma~\ref{lem:triple-line}, cf.~\cite[Lemma~3.2]{Lienkaemper2017}).

\begin{remark}
In earlier iterations of this work, we also constructed and formally verified in Lean~4 a $7$-neuron, $14$-codeword fiber-product disproof of Conjecture~\ref{conj:313} (\texttt{NeuralCodes/\allowbreak Conjecture313.lean}, $833$ lines) and a $6$-neuron neuron-duplication counterexample to both Conjecture~\ref{conj:313} and~\cite[Remark~3.4]{Gambacini2022} (\texttt{NeuralCodes/\allowbreak Conjecture313\_n6.lean}, $1{,}296$ lines). Because Theorem~\ref{thm:main} achieves the exact sharp threshold $n = 5$ with maximum codeword size~$4$, we present the $5$-neuron proof here; all three formalizations are archived together (Section~\ref{sec:lean}).
\end{remark}

\section{Preliminaries}

We follow the definitions and conventions of~\cite[Definitions~2.1--2.15 and Remark~2.5]{Gambacini2022}.

\begin{definition}[Neural codes and convex realizations]
A \emph{neural code} on $n$ neurons is a set $\C \subseteq 2^{[n]}$; following the standard convention~\cite{Gambacini2022,Chan2023,Jeffs2024}, we assume $\emptyset \in \C$. Given a family $\mathcal{U} = (U_1,\dots,U_n)$ of subsets of $\R^d$ (fixing the stimulus space $X = \R^d$ per~\cite[Remark~2.5]{Gambacini2022}), the \emph{codeword} at $x \in \R^d$ is
\[
  \mathrm{cw}_{\mathcal{U}}(x) := \{i \in [n] \mid x \in U_i\},
\]
and the code realized by $\mathcal{U}$ is $\C(\mathcal{U}) := \{\mathrm{cw}_{\mathcal{U}}(x) \mid x \in \R^d\}$. We say that $\C$ is \emph{open convex} (resp.~\emph{closed convex}, \emph{compact convex}) if there exist $d \ge 1$ and open (resp.~closed, compact) convex sets $U_1,\dots,U_n \subseteq \R^d$ such that $\C(\mathcal{U}) = \C$. Clearly, compact convex implies closed convex.
\end{definition}

\begin{definition}[Simplicial complex, links, and local goodness]
The \emph{simplicial complex} of $\C$ is $\Delta(\C) := \{\tau \subseteq [n] \mid \exists \sigma \in \C,\ \tau \subseteq \sigma\}$. For a face $\sigma \in \Delta(\C)$, its \emph{link} is the abstract simplicial complex of nonempty faces
\[
  \Lk_\sigma(\Delta(\C)) := \{\tau \in \Delta(\C) \mid \tau \neq \emptyset,\ \tau \cap \sigma = \emptyset,\ \tau \cup \sigma \in \Delta(\C)\}.
\]
A code $\C$ is \emph{locally good} if for every nonempty missing face $\sigma \in \Delta(\C) \setminus \C$, the geometric realization of $\Lk_\sigma(\Delta(\C))$ is contractible.
\end{definition}

To certify local goodness combinatorially without topological ambiguity, we use the strictly stronger notion of elementary collapsibility.

\begin{definition}[Elementary collapse and collapsibility]
Let $K$ be a finite nonempty abstract simplicial complex (viewed as a collection of nonempty simplices). A pair $(\tau,\sigma)$ of simplices in $K$ is a \emph{free pair} if $\tau \subsetneq \sigma$, $|\sigma| = |\tau| + 1$, and $\sigma$ is the unique simplex of $K$ properly containing $\tau$ (equivalently, $|\{\rho \in K \mid \tau \subseteq \rho\}| = 2$). Replacing $K$ by $K \setminus \{\tau,\sigma\}$ is an \emph{elementary collapse}. We call $K$ \emph{collapsible} if it can be reduced to a single vertex $\{\{v\}\}$ by a finite sequence of elementary collapses.
\end{definition}

By Whitehead's theorem~\cite{Whitehead1939}, every elementary collapse induces a strong deformation retraction on geometric realizations; hence every collapsible finite simplicial complex is contractible.

\section{Compact Convexity of $\C_4$, Local Goodness of $\C_5'$, and $n \le 4$ Sharpness}

Let $\C_4$ and $\C_5' = \C_4 \cup \{25\}$ be the $5$-neuron codes of Theorem~\ref{thm:main}. Since $25 \notin \C_4$, $25 \subset 2345 \in \C_4$, and every maximal codeword of $\C_4$ has size $3$ or $4$, part~(i) of Theorem~\ref{thm:main} is immediate.

\begin{proposition}[Compact convex realization of $\C_4$]\label{prop:compact}
The code $\C_4$ is compact convex (and hence closed convex) in $\R^2$.
\end{proposition}

\begin{proof}
Let $B := [-5,5] \times [0,3] \subset \R^2$, which is compact and convex. Define five bounded closed convex polygons $U_1,\dots,U_5 \subseteq B$ by intersecting $B$ with at most two closed half-planes:
\begin{align*}
  U_1 &= \{(x,y) \in B \mid 1 \le y \le 2\}, &
  U_2 &= \{(x,y) \in B \mid x \le -2y\}, \\
  U_3 &= \{(x,y) \in B \mid x \le y\}, &
  U_4 &= \{(x,y) \in B \mid -y \le x\}, \\
  U_5 &= \{(x,y) \in B \mid 2y \le x\}.
\end{align*}
Each $U_i$ is a closed subset of the compact box $B$ and an intersection of closed half-spaces, hence compact and convex. Any $(x,y) \notin B$ yields $\mathrm{cw}_{\mathcal{U}}(x,y) = \emptyset$ (witness $(0,-1)$). For $(x,y) \in B$:
\begin{itemize}[leftmargin=1.8em]
  \item When $y = 0$, the sign of $x$ yields $23$ for $x < 0$ (witness $(-1,0)$), $2345$ at $(0,0)$, and $45$ for $x > 0$ (witness $(1,0)$).
  \item When $y \in [1,2]$ (so $(x,y) \in U_1$), partitioning $x$ at $-2y < -y < y < 2y \le 4 < 5$ yields the five codewords $123, 13, 134, 14, 145$ (witnesses $y = \tfrac{3}{2}$ with $x = -3, -2, 0, 2, 3$).
  \item When $y \in (0,1) \cup (2,3]$ (so $(x,y) \notin U_1$), the same partition yields a subset of $\{23, 3, 34, 4, 45\}$ (for $y \in (2.5,3]$ we have $-2y < -5$ and $2y > 5$, leaving only $3, 34, 4$, whereas all five arise for $y \in (0,1)$, with witnesses $y = \tfrac{1}{2},\ x = -\tfrac{3}{4}, 0, \tfrac{3}{4}$ and $23, 45$ already witnessed at $y = 0$).
\end{itemize}
All $12$ codewords of $\C_4$ occur and no others arise, so $\C(\mathcal{U}) = \C_4$.
\end{proof}

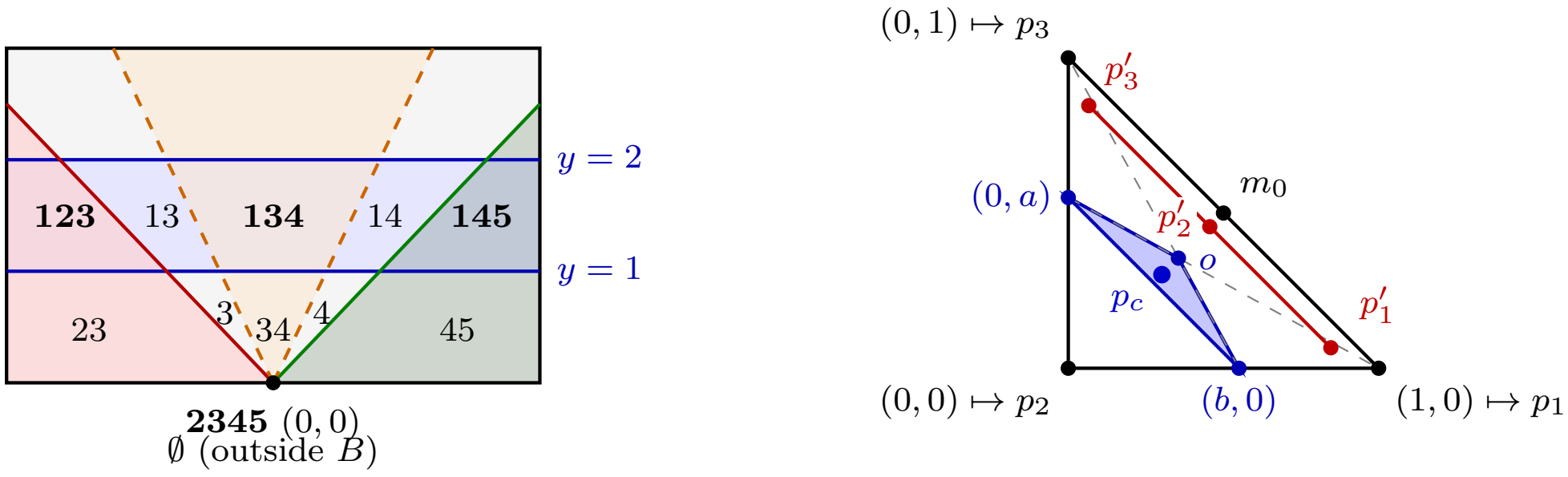
\begin{figure}[ht]
\centering
\begin{tikzpicture}[scale=0.80]
  \begin{scope}[xshift=0cm]
    \fill[gray!8] (-2.75,0) rectangle (2.75,3.45);
    \fill[blue!10] (-2.75,1.15) rectangle (2.75,2.30);
    \fill[red!18,opacity=0.65] (0,0) -- (-2.75,0) -- (-2.75,2.875) -- cycle;
    \fill[green!20!black,opacity=0.16] (0,0) -- (2.75,0) -- (2.75,2.875) -- cycle;
    \fill[orange!20,opacity=0.5] (0,0) -- (-1.65,3.45) -- (1.65,3.45) -- cycle;
    \draw[thick] (-2.75,0) rectangle (2.75,3.45);
    \draw[blue!70!black,thick] (-2.75,1.15) -- (2.75,1.15) node[right,font=\scriptsize] {$y=1$};
    \draw[blue!70!black,thick] (-2.75,2.30) -- (2.75,2.30) node[right,font=\scriptsize] {$y=2$};
    \draw[red!70!black,thick] (0,0) -- (-2.75,2.875);
    \draw[green!50!black,thick] (0,0) -- (2.75,2.875);
    \draw[orange!80!black,dashed,thick] (0,0) -- (-1.65,3.45);
    \draw[orange!80!black,dashed,thick] (0,0) -- (1.65,3.45);
    \fill[black] (0,0) circle (2.2pt);
    \node[below,font=\scriptsize] at (0,-0.08) {$\mathbf{2345}$ $(0,0)$};
    \node[font=\scriptsize] at (-2.15,1.72) {$\mathbf{123}$};
    \node[font=\scriptsize] at (-1.15,1.72) {$13$};
    \node[font=\scriptsize] at (0,1.72) {$\mathbf{134}$};
    \node[font=\scriptsize] at (1.15,1.72) {$14$};
    \node[font=\scriptsize] at (2.15,1.72) {$\mathbf{145}$};
    \node[font=\scriptsize] at (-1.9,0.55) {$23$};
    \node[font=\scriptsize] at (-0.50,0.72) {$3$};
    \node[font=\scriptsize] at (0,0.55) {$34$};
    \node[font=\scriptsize] at (0.50,0.72) {$4$};
    \node[font=\scriptsize] at (1.9,0.55) {$45$};
    \node[font=\scriptsize] at (0,-0.72) {$\emptyset$ (outside $B$)};
    \node[font=\footnotesize,align=center] at (0,-1.52) {(a) Compact convex realization of $\C_4$\\[-1pt]in $B=[-5,5]\times[0,3]$};
  \end{scope}

  \begin{scope}[xshift=8.2cm,yshift=0.15cm,scale=3.2]
    \coordinate (P2) at (0,0);
    \coordinate (P1) at (1,0);
    \coordinate (P3) at (0,1);
    \coordinate (Q1) at (0,0.55);
    \coordinate (Q2) at (0.55,0);
    \coordinate (O)  at (0.3548,0.3548);
    \coordinate (PC) at (0.3016,0.3016);
    \coordinate (M0) at (0.5,0.5);
    \coordinate (P1p) at (0.846,0.066);
    \coordinate (P3p) at (0.066,0.846);
    \coordinate (P2p) at (0.456,0.456);

    \fill[blue!22] (Q1) -- (Q2) -- (O) -- cycle;
    \draw[blue!70!black,thick] (Q1) -- (Q2) -- (O) -- cycle;
    \draw[thick] (P2) -- (P1) -- (P3) -- cycle;
    \draw[gray,dashed] (Q1) -- (P1);
    \draw[gray,dashed] (Q2) -- (P3);
    \draw[red!75!black,thick] (P1p) -- (P3p);
    \fill (P2) circle (0.7pt) node[below left,font=\scriptsize] {$(0,0)\mapsto p_2$};
    \fill (P1) circle (0.7pt) node[below right,font=\scriptsize] {$(1,0)\mapsto p_1$};
    \fill (P3) circle (0.7pt) node[above left,font=\scriptsize] {$(0,1)\mapsto p_3$};
    \fill[blue!70!black] (Q1) circle (0.7pt) node[left,font=\scriptsize] {$(0,a)$};
    \fill[blue!70!black] (Q2) circle (0.7pt) node[below,font=\scriptsize] {$(b,0)$};
    \fill[blue!70!black] (O) circle (0.7pt) node[right,xshift=1pt,yshift=-1pt,font=\scriptsize] {$o$};
    \fill[blue!80!black] (PC) circle (0.8pt) node[below left,font=\scriptsize] {$p_c$};
    \fill (M0) circle (0.7pt) node[above right,font=\scriptsize] {$m_0$};
    \fill[red!75!black] (P1p) circle (0.7pt) node[above right,xshift=3pt,yshift=2pt,font=\scriptsize] {$p_1'$};
    \fill[red!75!black] (P2p) circle (0.7pt) node[left,xshift=-3pt,yshift=2pt,fill=white,inner sep=0.6pt,font=\scriptsize] {$p_2'$};
    \fill[red!75!black] (P3p) circle (0.7pt) node[above right,font=\scriptsize] {$p_3'$};
    \node[font=\footnotesize,align=center] at (0.5,-0.52) {(b) Pullback triangle\\[-1pt]$\conv\{(0,a),(b,0),o\} \subseteq \widetilde{K}$};
  \end{scope}
\end{tikzpicture}
\caption{Geometric constructions for Theorem~\ref{thm:main}. Left: explicit compact convex realization of $\C_4$ in $B=[-5,5]\times[0,3]\subset\R^2$. Right: the $2$-dimensional affine pullback $\Phi : \R^2 \to \R^d$ sending $(0,0),(1,0),(0,1)$ to witnesses of $25, 123, 145$, forcing $o \in (\widetilde{V}_2 \cap \widetilde{V}_3) \cap (\widetilde{V}_4 \cap \widetilde{V}_5) = \widetilde{K}$, $p_c \in \intr(\widetilde{K})$, and the shifted segment $\overline{p_1'p_3'}$ (containing $p_2'$) contradicting Lemma~\ref{lem:triple-line}.}
\label{fig:geometry}
\end{figure}

\begin{proposition}[Local goodness of $\C_5'$]\label{prop:locally-good}
Every missing nonempty face $\sigma \in \Delta(\C_5') \setminus \C_5'$ has an elementary collapsible link $\Lk_\sigma(\Delta(\C_5'))$. Consequently, $\C_5'$ is locally good.
\end{proposition}

\begin{proof}
The simplicial complex $\Delta(\C_5')$ contains $24$ faces (including $\emptyset$), of which $13$ lie in $\C_5'$, leaving exactly $11$ missing nonempty faces in $\Delta(\C_5') \setminus \C_5'$. Six of these ($12, 15, 234, 235, 245, 345$) have links that are already single vertices ($3, 4, 5, 4, 3, 2$, respectively). Table~\ref{tab:collapse} records explicit free-pair elementary collapse sequences reducing the remaining $5$ links ($3$ multi-facet links and $2$ single-edge links) to a single vertex. By~\cite{Whitehead1939}, all $11$ links are contractible.
\end{proof}

\begin{table}[ht]
\centering
\caption{Explicit elementary collapse sequences for all $11$ missing nonempty faces in $\Delta(\C_5') \setminus \C_5'$ (1-indexed). The final six faces already have single-vertex links.}
\label{tab:collapse}
\small
\begin{tabular}{@{}cllc@{}}
\toprule
$\sigma$ & Facets of $\Lk_\sigma(\Delta(\C_5'))$ & Free-pair collapse sequence $(\tau,\sigma')$ & Vertex \\
\midrule
$1$  & $23,\; 34,\; 45$ & $(2,23),(5,45),(4,34)$ & $3$ \\
$2$  & $13,\; 345$      & $(45,345),(1,13),(4,34),(5,35)$ & $3$ \\
$5$  & $14,\; 234$      & $(34,234),(3,23),(1,14),(4,24)$ & $2$ \\
$24$ & $35$             & $(5,35)$ & $3$ \\
$35$ & $24$             & $(4,24)$ & $2$ \\
\midrule
$12, 15, 234, 235, 245, 345$ & single vertex ($3, 4, 5, 4, 3, 2$) & (none required) & $3, 4, 5, 4, 3, 2$ \\
\bottomrule
\end{tabular}
\end{table}

To show that $n = 5$ is sharp for both phenomena, we record the elementary $n \le 4$ characterization.

\begin{proposition}[Sharpness at $n \le 4$]\label{prop:sharp4}
Let $\C$ be a neural code on $n \le 4$ neurons.
\begin{enumerate}[label=\textup{(\roman*)}]
  \item If $\C$ is locally good, then $\C$ is max-intersection-complete (every nonempty intersection of maximal codewords belongs to $\C$), and hence $\C$ is both open convex and closed convex.
  \item Closed convexity is monotone on $n \le 4$ neurons: if $\C$ is closed convex and $w \in \Delta(\C) \setminus \C$, then $\C \cup \{w\}$ is closed convex.
\end{enumerate}
\end{proposition}

\begin{proof}
Suppose $\sigma \neq \emptyset$ is a proper intersection of maximal faces of $\Delta(\C)$, and let $\tau_1,\dots,\tau_k \in \Delta(\C)$ ($k \ge 2$) be all maximal faces containing $\sigma$. Then every face of $K := \Lk_\sigma(\Delta(\C))$ is contained in $[n] \setminus \sigma$, which has cardinality at most $3$. The sets $\alpha_i := \tau_i \setminus \sigma$ are precisely the maximal faces of $K$ and satisfy $\bigcap_{i=1}^k \alpha_i = \emptyset$. Any simplicial complex on at most $3$ vertices having at least two maximal faces with empty common intersection is either disconnected or the hollow triangle $S^1$ (three edges on $3$ vertices with no $2$-simplex), neither of which is contractible. Thus $\sigma$ cannot be missing from a locally good code $\C$, proving that $\C$ is max-intersection-complete. By~\cite[Theorem~1.2]{Cruz2019}, every max-intersection-complete code is both open convex and closed convex, establishing~(i). For~(ii), if $\C$ is closed convex then $\C$ is locally good~\cite{Cruz2019}, hence max-intersection-complete by~(i); adding $w \in \Delta(\C) \setminus \C$ leaves the maximal codewords unchanged and therefore preserves max-intersection-completeness, so $\C \cup \{w\}$ is closed convex.
\end{proof}

\section{Non-Convexity of $\C_5'$ (Open and Closed)}

Both the non-open-convexity and non-closed-convexity of $\C_5'$ follow from a single abstract open-convexity obstruction (a self-contained formulation of~\cite[Lemma~3.2]{Lienkaemper2017} requiring no global line-disjointness hypothesis).

\begin{lemma}[Open-segment lemma]\label{lem:open-seg}
Let $E$ be a normed real vector space and $W \subseteq E$ an open convex set. If $q \in \cl(W)$ and $p \in W$, then $(1-a)q + ap \in W$ for every $a \in (0,1)$.
\end{lemma}

\begin{proof}
Choose $\varepsilon > 0$ such that $B(p,\varepsilon) \subseteq W$. Since $q \in \cl(W)$, pick $w \in W$ with $\|q-w\| < \frac{a\varepsilon}{1-a}$. Setting $p' := p + \frac{1-a}{a}(q-w)$, we have $\|p'-p\| < \varepsilon$, hence $p' \in W$. By convexity of $W$, $(1-a)q + ap = (1-a)w + ap' \in W$.
\end{proof}

\begin{lemma}[Abstract triple-line obstruction]\label{lem:triple-line}
Let $E$ be a normed real vector space and let $W_1, W_2, W_3, W_{123} \subseteq E$ be open convex sets such that $W_{123} \subseteq W_1 \cap W_2 \cap W_3$, $W_1 \cap W_2 \subseteq W_{123}$, and $W_3 \cap W_2 \subseteq W_{123}$. Suppose there exist $p_1 \in W_1$, $p_3 \in W_3$, $p_c \in W_{123}$, and $t_0 \in (0,1)$ such that $p_2 := (1-t_0)p_1 + t_0 p_3 \in W_2$. Then $p_2 \in W_{123}$.
\end{lemma}

\begin{proof}
Assume for contradiction that $p_2 \notin W_{123}$. Define $\gamma(s) := (1-s)p_2 + s p_c$ for $s \in [0,1]$; by convexity of $W_2$, $\gamma([0,1]) \subseteq W_2$. The set $S := \{s \in [0,1] \mid \gamma(s) \notin W_{123}\}$ is closed (as $W_{123}$ is open) and contains $0$, so $s^* := \sup S \in S$. Since $\gamma(1) = p_c \in W_{123}$, we have $s^* \in [0,1)$, $q := \gamma(s^*) \in W_2 \setminus W_{123}$, and $\gamma(s) \in W_{123}$ for all $s \in (s^*,1]$.

Because $W_2$ is open at $q$, choose $\delta > 0$ small enough that
\[
  \delta < \frac{(1-s^*)\min(t_0,1-t_0)}{2}
\]
and both $l := q - \delta(p_3 - p_1)$ and $r := q + \delta(p_3 - p_1)$ lie in $W_2$. We claim $l \in W_1$ and $r \in W_3$:
\begin{itemize}[leftmargin=1.8em]
  \item \emph{Case $s^* = 0$.} Then $q = p_2 = (1-t_0)p_1 + t_0 p_3$. Since $\gamma(s) \in W_{123} \subseteq W_1 \cap W_3$ for all $s \in (0,1]$, we have $q \in \cl(W_1) \cap \cl(W_3)$. Direct algebra gives
  \[
    l = \left(1 - \frac{\delta}{t_0}\right) q + \frac{\delta}{t_0} p_1, \qquad
    r = \left(1 - \frac{\delta}{1-t_0}\right) q + \frac{\delta}{1-t_0} p_3,
  \]
  with $\frac{\delta}{t_0}, \frac{\delta}{1-t_0} \in (0,1)$, so Lemma~\ref{lem:open-seg} yields $l \in W_1$ and $r \in W_3$.
  \item \emph{Case $s^* > 0$.} Set $\alpha := \delta/t_0 < 1-s^*$ and $\beta := \delta/(1-t_0) < 1-s^*$. Then $s_1 := s^*/(1-\alpha)$ and $s_2 := s^*/(1-\beta)$ both lie in $(s^*,1]$, so $\gamma(s_1) \in W_1$ and $\gamma(s_2) \in W_3$. Direct calculation confirms
  \[
    l = (1-\alpha)\gamma(s_1) + \alpha p_1 \in W_1, \qquad
    r = (1-\beta)\gamma(s_2) + \beta p_3 \in W_3.
  \]
\end{itemize}
In both cases, $l \in W_1 \cap W_2 \subseteq W_{123}$ and $r \in W_3 \cap W_2 \subseteq W_{123}$. By convexity of $W_{123}$, $q = \frac{1}{2}l + \frac{1}{2}r \in W_{123}$, contradicting $q \notin W_{123}$.
\end{proof}

\begin{theorem}[$\C_5'$ is not open convex]\label{thm:not-open}
The code $\C_5'$ admits no open convex realization in $\R^d$ for any $d \ge 1$.
\end{theorem}

\begin{proof}
Suppose $U_1,\dots,U_5 \subseteq \R^d$ is an open convex realization of $\C_5'$. Set $W_1 := U_2 \cap U_3$, $W_2 := U_3 \cap U_4$, $W_3 := U_4 \cap U_5$, and $W_{123} := U_2 \cap U_3 \cap U_4 \cap U_5$. Every codeword of $\C_5'$ containing $234$ or $345$ equals $2345$ (note that the added codeword $25$ contains neither $3$ nor $4$), so $W_1 \cap W_2 \subseteq W_{123}$ and $W_3 \cap W_2 \subseteq W_{123}$. Every codeword containing $1$ contains $3$ or $4$ (so $U_1 \subseteq U_3 \cup U_4$), and no codeword equals $12345$ (so $U_1 \cap W_{123} = \emptyset$).

Pick $p_1$ with codeword $123$, $p_3$ with codeword $145$, and $p_c$ with codeword $2345$. Then $p_1 \in U_1 \cap W_1$ ($p_1 \notin U_4$), $p_3 \in U_1 \cap W_3$ ($p_3 \notin U_3$), and $p_c \in W_{123}$. The segment $\overline{p_1 p_3} \subseteq U_1 \subseteq U_3 \cup U_4$ is covered by the two open sets $U_3$ and $U_4$, with $p_1 \in U_3$ and $p_3 \in U_4$. By connectedness of $[0,1]$, there exists $t_0 \in (0,1)$ such that $p_2 := (1-t_0)p_1 + t_0 p_3 \in U_1 \cap U_3 \cap U_4 = U_1 \cap W_2$. Since $p_2 \in U_1$, we have $p_2 \notin W_{123}$, contradicting Lemma~\ref{lem:triple-line}.
\end{proof}

\begin{theorem}[$\C_5'$ is not closed convex]\label{thm:not-closed}
The code $\C_5'$ admits no closed convex realization in $\R^d$ for any $d \ge 1$.
\end{theorem}

\begin{proof}
Suppose $V_1,\dots,V_5 \subseteq \R^d$ is a closed convex realization of $\C_5'$. Pick witness points $p_1$ with codeword $123$, $p_2$ with codeword $25$, and $p_3$ with codeword $145$. Define the continuous affine map
\[
  \Phi : \R^2 \longrightarrow \R^d, \qquad \Phi(u,v) := (1-u-v)p_2 + u p_1 + v p_3,
\]
and pull back each receptive field to $\widetilde{V}_i := \Phi^{-1}(V_i) \subseteq \R^2$. Each $\widetilde{V}_i$ is closed and convex in $\R^2$ and inherits all set-theoretic inclusions and disjointness relations of $\C_5'$. Define the fourfold intersection
\[
  \widetilde{K} := \widetilde{V}_2 \cap \widetilde{V}_3 \cap \widetilde{V}_4 \cap \widetilde{V}_5.
\]
Direct inspection of the $13$ codewords of $\C_5'$ yields:
\begin{enumerate}[label=(\alph*)]
  \item $\widetilde{V}_2 \subseteq \widetilde{V}_3 \cup \widetilde{V}_5$, $\widetilde{V}_5 \subseteq \widetilde{V}_2 \cup \widetilde{V}_4$, and $\widetilde{V}_1 \subseteq \widetilde{V}_3 \cup \widetilde{V}_4$;
  \item $\widetilde{K} = \widetilde{V}_3 \cap \widetilde{V}_5 = \widetilde{V}_2 \cap \widetilde{V}_4 = \widetilde{V}_2 \cap \widetilde{V}_3 \cap \widetilde{V}_4 = \widetilde{V}_3 \cap \widetilde{V}_4 \cap \widetilde{V}_5$;
  \item $\widetilde{V}_1 \cap \widetilde{K} = \emptyset$.
\end{enumerate}

We locate three strictly interior edge points in $\R^2$ using only connectedness of $[0,1]$ for two closed sets:
\begin{enumerate}[label=\arabic*.]
  \item Since $(0,0), (1,0) \in \widetilde{V}_2$, the segment $(0,0)\text{--}(1,0)$ lies in $\widetilde{V}_2 \subseteq \widetilde{V}_3 \cup \widetilde{V}_5$, with $(0,0) \in \widetilde{V}_5 \setminus \widetilde{V}_3$ and $(1,0) \in \widetilde{V}_3 \setminus \widetilde{V}_5$. Hence there exists $b \in (0,1)$ with $(b,0) \in \widetilde{V}_3 \cap \widetilde{V}_5 = \widetilde{K}$.
  \item Since $(0,0), (0,1) \in \widetilde{V}_5$, the segment $(0,0)\text{--}(0,1)$ lies in $\widetilde{V}_5 \subseteq \widetilde{V}_2 \cup \widetilde{V}_4$, with $(0,0) \in \widetilde{V}_2 \setminus \widetilde{V}_4$ and $(0,1) \in \widetilde{V}_4 \setminus \widetilde{V}_2$. Hence there exists $a \in (0,1)$ with $(0,a) \in \widetilde{V}_2 \cap \widetilde{V}_4 = \widetilde{K}$.
  \item Since $(1,0), (0,1) \in \widetilde{V}_1$, the segment $(1,0)\text{--}(0,1)$ lies in $\widetilde{V}_1 \subseteq \widetilde{V}_3 \cup \widetilde{V}_4$, with $(1,0) \in \widetilde{V}_3 \setminus \widetilde{V}_4$ and $(0,1) \in \widetilde{V}_4 \setminus \widetilde{V}_3$. Hence there exists $t_0 \in (0,1)$ such that $m_0 := (1-t_0, t_0) \in \widetilde{V}_1 \cap \widetilde{V}_3 \cap \widetilde{V}_4$.
\end{enumerate}

Now consider the intersection point of the chords $(0,a)\text{--}(1,0)$ and $(b,0)\text{--}(0,1)$:
\[
  o := \left(\frac{b(1-a)}{1-ab},\; \frac{a(1-b)}{1-ab}\right) \in \R^2
  \qquad (\text{note } 1 - ab > 0).
\]
Crucially, both $(0,a) \in \widetilde{K}$ and $(1,0)$ (witness of $123$) lie in the convex set $\widetilde{V}_2 \cap \widetilde{V}_3$, while both $(b,0) \in \widetilde{K}$ and $(0,1)$ (witness of $145$) lie in the convex set $\widetilde{V}_4 \cap \widetilde{V}_5$. Direct verification gives the convex combinations
\[
  o = \frac{1-b}{1-ab}(0,a) + \frac{b(1-a)}{1-ab}(1,0) \in \widetilde{V}_2 \cap \widetilde{V}_3, \qquad
  o = \frac{1-a}{1-ab}(b,0) + \frac{a(1-b)}{1-ab}(0,1) \in \widetilde{V}_4 \cap \widetilde{V}_5.
\]
Intersecting these two memberships yields $o \in (\widetilde{V}_2 \cap \widetilde{V}_3) \cap (\widetilde{V}_4 \cap \widetilde{V}_5) = \widetilde{K}$, completely bypassing any interference from the codeword $25$.

The edge vectors $(b,0)-(0,a) = (b,-a)$ and $o-(0,a) = \frac{1-a}{1-ab}(b,-ab)$ of the triangle $\conv\{(0,a),(b,0),o\} \subseteq \widetilde{K}$ have strictly positive determinant:
\[
  \det\begin{pmatrix} b & \frac{b(1-a)}{1-ab} \\ -a & \frac{-ab(1-a)}{1-ab} \end{pmatrix}
  = \frac{ab(1-a)(1-b)}{1-ab} > 0.
\]
Consequently, the barycenter $p_c := \frac{1}{3}((0,a) + (b,0) + o)$ lies in the interior $\intr(\widetilde{K})$ in $\R^2$ (see Figure~\ref{fig:geometry}(b)).

Finally, define the four open convex sets in $\R^2$:
\[
  W_1 := \intr(\widetilde{V}_2 \cap \widetilde{V}_3), \quad
  W_2 := \intr(\widetilde{V}_3 \cap \widetilde{V}_4), \quad
  W_3 := \intr(\widetilde{V}_4 \cap \widetilde{V}_5), \quad
  W_{123} := \intr(\widetilde{K}).
\]
By~(b) and $\intr(A \cap B) = \intr(A) \cap \intr(B)$, we have $W_{123} \subseteq W_1 \cap W_2 \cap W_3$ and $W_1 \cap W_2 = W_3 \cap W_2 = W_{123}$. Since $m_0 \in \widetilde{V}_1$, property~(c) gives $m_0 \notin \widetilde{K}$. Because $\widetilde{K}$ is closed, there exists $\lambda \in (0,1)$ sufficiently small that $p_2' := (1-\lambda)m_0 + \lambda p_c \notin \widetilde{K}$, and hence $p_2' \notin W_{123}$. On the other hand, for any convex set $C \subseteq \R^2$, if $x \in C$ and $y \in \intr(C)$ then $(1-\lambda)x + \lambda y \in \intr(C)$ (since $(1-\lambda)x + \lambda B(y,\varepsilon) \subseteq C$ whenever $B(y,\varepsilon) \subseteq C$). Applying this to
\[
  p_1' := (1-\lambda)(1,0) + \lambda p_c \in W_1, \quad
  p_2' := (1-\lambda)m_0 + \lambda p_c \in W_2, \quad
  p_3' := (1-\lambda)(0,1) + \lambda p_c \in W_3,
\]
and observing that $p_2' = (1-t_0)p_1' + t_0 p_3'$, we obtain a direct contradiction with Lemma~\ref{lem:triple-line}.
\end{proof}

\begin{proof}[Proof of Theorem~\ref{thm:main} and Corollary~\ref{cor:sharp}]
Theorem~\ref{thm:main}(i)--(iv) follow from Propositions~\ref{prop:compact} and~\ref{prop:locally-good} and Theorems~\ref{thm:not-open} and~\ref{thm:not-closed}. Combining Theorem~\ref{thm:main} with Proposition~\ref{prop:sharp4} yields the sharp threshold $n = 5$ (adding dummy neurons extends $n = 5$ to all $n \ge 5$). For the minimum codeword count on $n = 5$ neurons, by~\cite{Goldrup2020} (see also~\cite[Section~3.4]{Gambacini2022}) any $5$-neuron locally good code that is neither open nor closed convex has simplicial complex $\Delta(\C_4)$ up to relabeling. Every nonempty non-maximal codeword of $\C_4$ has a non-contractible link in $\Delta(\C_4)$ (disconnected for $13, 14, 23, 34, 45$, and homotopy equivalent to $S^1$ for $3, 4$), so $\C_4$ ($12$ codewords) is the unique minimal locally good code with simplicial complex $\Delta(\C_4)$. Since $\C_4$ itself is closed convex by Proposition~\ref{prop:compact}, any $5$-neuron locally good non-convex code must strictly contain $\C_4$ and thus have at least $13$ codewords, attained by $\C_5'$.
\end{proof}

\section{Formal Verification in Lean 4}\label{sec:lean}

To eliminate any possibility of overlooked edge cases in either the combinatorial link checks or the Euclidean geometry arguments, we formalized Theorem~\ref{thm:main} completely in Lean~4.33.1 with Mathlib (file \texttt{NeuralCodes/\allowbreak Conjecture313\_n5.lean}, $1{,}262$ lines, using $0$-indexed \texttt{Fin 5} for $\{1,\dots,5\}$). The complete formalization, Lake configuration, and preprint are publicly archived at \url{https://github.com/liuweid95-hash/neural-codes-six-neurons} and permanently archived on Zenodo at \url{https://doi.org/10.5281/zenodo.24598229}. The file compiles with \texttt{0 errors}, \texttt{0 warnings}, and \texttt{0 sorry}, and \texttt{\#print axioms} \texttt{five\_neuron\_\allowbreak sharp\_breakthrough} confirms that the entire proof depends solely on the standard axioms \texttt{[propext, \allowbreak Classical.choice, \allowbreak Quot.sound]}. Table~\ref{tab:lean} summarizes the correspondence between paper results and Lean~4 declarations. Specifically, the Lean~4 theorem \texttt{five\_neuron\_\allowbreak sharp\_breakthrough} formally verifies all parts of Theorem~\ref{thm:main} for the explicit $5$-neuron pair $\C_4 \subsetneq \C_5'$; the minimality lower bounds ($n = 5$ minimal neuron count in Proposition~\ref{prop:sharp4} and $13$ minimal codewords in Corollary~\ref{cor:sharp}) are established by the combinatorial proofs in this paper together with~\cite{Goldrup2020,Cruz2019} rather than formalized in Lean~4.

\begin{table}[ht]
\centering
\caption{Correspondence between paper results and Lean~4 declarations in \texttt{NeuralCodes/Conjecture313\_n5.lean}.}
\label{tab:lean}
\footnotesize
\setlength{\tabcolsep}{5pt}
\begin{tabular}{@{}l>{\raggedright\arraybackslash}p{7.4cm}l@{}}
\toprule
Paper Result & Lean~4 Declaration & Verification Method \\
\midrule
Theorem~\ref{thm:main}(i) & \texttt{C4\_ssubset\_C5\_prime}, \texttt{deltaOf\_C5\_prime\_eq}, \texttt{C5\_prime\_card\_le\_four} & Kernel \texttt{decide} \\
Proposition~\ref{prop:compact} & \texttt{C4\_isCompactConvex}, \texttt{C4\_isClosedConvex} & Explicit polygons in $B \subset \R^2$ \\
Proposition~\ref{prop:locally-good} & \texttt{C5\_prime\_locallyGood}, \texttt{verifyCollapse\_sound} & All $11$ links via \texttt{decide} \\
Lemma~\ref{lem:triple-line} & \texttt{open\_convex\_triple\_line\_impossible} & General normed space $E$ \\
Theorem~\ref{thm:not-open} & \texttt{C5\_prime\_not\_open\_convex} & Connectedness + Lemma~\ref{lem:triple-line} \\
Theorem~\ref{thm:not-closed} & \texttt{C5\_prime\_not\_closed\_convex} & Pullback $\Phi$ + $2\times 2$ Jacobian \\
Theorem~\ref{thm:main} & \texttt{five\_neuron\_sharp\_breakthrough} & Combined main theorem \\
\bottomrule
\end{tabular}
\end{table}

The same repository also contains our earlier verified $6$-neuron (\texttt{NeuralCodes/\allowbreak Conjecture313\_\allowbreak n6.lean}, $1{,}296$ lines) and $7$-neuron (\texttt{NeuralCodes/\allowbreak Conjecture313.lean}, $833$ lines) formalizations, likewise verified with zero \texttt{sorry} and standard axioms only.

\section{Concluding Remarks and Open Problems}

Theorem~\ref{thm:main} and Proposition~\ref{prop:sharp4} completely determine the minimal neuron threshold $n = 5$ for both locally good non-convex codes and non-monotonicity of closed convexity, while simultaneously achieving maximum codeword size~$4$. Two natural directions remain open.

\begin{openproblem}[Complete closed-convexity classification on $\Delta(\C_4)$]
Since~\cite[Theorem~3.8]{Matusevich2023} characterizes open convexity for $n \le 5$ via wheel frames and Theorem~\ref{thm:main} shows that $\Delta(\C_4)$ supports both closed convex codes (such as $\C_4$) and locally good codes that are neither open nor closed convex (such as $\C_5' = \C_4 \cup \{25\}$), which exact subfamily of the $2^{12} = 4{,}096$ locally good codes with simplicial complex $\Delta(\C_4)$ admits closed convex realizations?
\end{openproblem}

\begin{openproblem}[Non-monotonicity with codeword size at most $3$]
Theorem~\ref{thm:main} answers~\cite[Remark~3.4]{Gambacini2022} for codeword size at most~$4$. Does there exist a closed convex neural code $\C$ (on some $n \ge 5$ neurons) and a non-maximal codeword $w \in \Delta(\C) \setminus \C$ such that $\C \cup \{w\}$ is not closed convex and every codeword of $\C$ has size at most~$3$?
\end{openproblem}

\section*{Acknowledgments and Formalization Note}

AI assistants (Gemini / Antigravity) were used for exploratory combinatorial search and Lean~4 formalization engineering. All combinatorial, geometric, and logical claims in Theorem~\ref{thm:main} were independently machine-verified from first principles by the Lean~4 kernel (\texttt{0 sorry}, standard axioms only), and the author takes full responsibility for the mathematical content of this paper.

\bibliographystyle{amsplain}
\bibliography{refs}

\end{document}